\documentclass[11pt,reqno]{amsart}
\usepackage[T1]{fontenc}
\usepackage[letterpaper,textwidth=372pt,textheight=596pt,centering]{geometry}
\usepackage{lmodern,mathtools,amssymb,microtype}
\usepackage{tikz}
\usetikzlibrary{arrows.meta,calc}
\usepackage[hidelinks,unicode,bookmarksnumbered]{hyperref}
\hypersetup{pdftitle={Bridge Number and Delta-Crossings of Knots},
  pdfsubject={Knot theory},pdfkeywords={bridge number, delta-crossing number, trefoil, plane multigraph}}
\newtheorem{theorem}{Theorem}[section]
\newtheorem{lemma}[theorem]{Lemma}
\newtheorem{proposition}[theorem]{Proposition}
\newtheorem{corollary}[theorem]{Corollary}
\DeclareMathOperator{\br}{br}
\newcommand{\cdel}{c_{\Delta}}
\newcommand{\TT}{\mathcal{T}}
\newcommand{\splic}{\mathbin{\#}}
\newcommand{\doiurl}[1]{\href{https://doi.org/#1}{\nolinkurl{doi:#1}}}
\newcommand{\arxivurl}[1]{\href{https://arxiv.org/abs/#1}{\nolinkurl{arXiv:#1}}}
\title[Bridge number and delta-crossings]{Bridge number and delta-crossings of knots}
\author{Gene Du}
\email{\href{mailto:042018genedu@gmail.com}{042018genedu@gmail.com}}
\hypersetup{pdfauthor={Gene Du}}


\definecolor{ink}{gray}{0.04}
\definecolor{accent}{gray}{0.32}
\definecolor{mild}{gray}{0.08}
\definecolor{guidegray}{gray}{0.52}
\definecolor{extremum}{gray}{0}
\tikzset{strand/.style={line width=1.25pt,draw=ink,line cap=round,line join=round},
over/.style={strand,preaction={draw=white,line width=5.0pt,line cap=round}},
conn/.style={strand,draw=accent},guide/.style={thin,draw=guidegray,dashed},
lbl/.style={font=\small,text=mild}}
\newcommand{\openblock}[1]{%
 \draw[guide] (0,0) circle(1);
 \foreach \a in {0,120,240}{
  \begin{scope}[rotate=\a]
   \draw[strand] (1,0).. controls (.79,.14) and (.65,.22)..(.38105,.22)
   --(-.38105,.22).. controls (-.65,.22) and (-.79,.14)..(-1,0);
  \end{scope}}
 \foreach \a in {0,120,240}{
  \begin{scope}[rotate=\a]
   \clip (.38105,.22)circle(.198);
   \ifnum#1=1 \pgftransformrotate{240} \fi
   \ifnum#1=2 \ifnum\a=0 \pgftransformrotate{240} \fi\fi
   \draw[over] (1,0).. controls (.79,.14) and (.65,.22)..(.38105,.22)
   --(-.38105,.22).. controls (-.65,.22) and (-.79,.14)..(-1,0);
  \end{scope}}}
\newcommand{\sixnumbers}{\foreach \i [count=\j] in {0,60,...,300}{\node[lbl] at (\i:1.23) {\j};}}
\newcommand{\caps}[1]{%
 \foreach \a in {0,120,240}{\begin{scope}[rotate={\a+#1}]
  \ifnum#1=0
  \draw[conn] (1,0).. controls (1.945,-.630) and (.4279,2.004)..(.5,.8660254);
  \else
  \draw[conn] (1,0).. controls (1.945,.630) and (1.5181,1.3694)..(.5,.8660254);
  \fi
 \end{scope}}}
\newcommand{\firstfig}{%
\begin{tikzpicture}[scale=.88]
 \begin{scope}[xshift=-51mm]\openblock{0}\sixnumbers
 \node[lbl] at (0,-1.58){$\Delta$-crossing};\end{scope}
 \begin{scope}[xshift=-17mm]\openblock{1}\sixnumbers
 \node[lbl] at (0,-1.58){Its mirror};\end{scope}
 \begin{scope}[xshift=17mm]\openblock{2}\sixnumbers
 \node[lbl] at (0,-1.58){Total order};\end{scope}
 \begin{scope}[xshift=51mm]
 \draw[guide] (0,0) circle(1);
 \foreach \a in {0,60,...,300}{\draw[conn] (0,0)--(\a:1);}
 \fill[ink](0,0)circle(.095);\sixnumbers
 \node[lbl] at (0,-1.58){Graph vertex};\end{scope}
\end{tikzpicture}}
\newcommand{\cutfig}{%
\begin{tikzpicture}[scale=.89]
 \foreach \y in {1.05,-1.05}{
 \draw[conn] (0,\y) .. controls (-2.45,\y) and (-2.45,0)..(0,0);
 \draw[conn] (0,\y) .. controls (-1.3,\y) and (-1.3,0)..(0,0);
 \draw[conn] (0,\y) .. controls (-.40,\y) and (-.40,0)..(0,0);
 }
 \draw[strand] (0,1.05)..controls(1.6,1.05) and (1.6,-1.05)..(0,-1.05);
 \draw[strand] (0,1.05)..controls(2.3,1.05) and (2.3,-1.05)..(0,-1.05);
 \draw[strand] (0,1.05)..controls(.86,1.05) and (.86,-1.05)..(0,-1.05);
 \foreach \y in {1.05,0,-1.05}{\fill[ink](0,\y)circle(.075);}
 \node[above] at (0,1.08){$P$};\node[below] at (0,-1.08){$Q$};\node[right]at(0,0){$v$};
 \node[right] at(1.72,0){$e_*$};
 \draw[mild,-{Stealth[length=5pt]}](2.85,0)--(3.65,0);
 \begin{scope}[xshift=70mm]
 \draw[guide] (-2.1,.64)--(2.2,.64);\draw[guide] (-2.1,-.64)--(2.2,-.64);
 \foreach \x in {-1.65,-.8,.05}{
 \draw[conn] (\x,1.17)--(\x,.72)..controls(\x,.35) and (-.8,.3)..(-.8,0);
 \draw[conn] (\x,-1.17)--(\x,-.72)..controls(\x,-.35) and (-.8,-.3)..(-.8,0);}
 \fill[ink](-.8,0)circle(.075);\node[right]at(-.72,0){$v$};
 \draw[strand] (.52,1.17)--(.52,-1.17);\draw[strand] (1.12,1.17)--(1.12,-1.17);\draw[strand](1.72,1.17)--(1.72,-1.17);
 \node[right]at(1.72,0){$e_*$};
 \node[right,text=mild,font=\small]at(2.28,.64){before};
 \node[right,text=mild,font=\small]at(2.28,-.64){after};
 \end{scope}
\end{tikzpicture}}
\newcommand{\braidpic}{%
 \draw[strand] (-.65,1)..controls(-.65,.7)and(0,.7)..(0,.38)
 ..controls(0,.05)and(.65,.05)..(.65,-.25)--(.65,-.93);
 \draw[strand] (0,1)..controls(0,.7)and(-.65,.7)..(-.65,.38)--(-.65,-.25)
 ..controls(-.65,-.56)and(0,-.56)..(0,-.93);
 \draw[strand] (.65,1)--(.65,.38)..controls(.65,.05)and(0,.05)..(0,-.25)
 ..controls(0,-.56)and(-.65,-.56)..(-.65,-.93);
 \begin{scope}\clip (-.325,.695) circle(.21);
 \draw[over] (-.65,1)..controls(-.65,.7)and(0,.7)..(0,.38);\end{scope}
 \begin{scope}\clip (.325,.06) circle(.21);
 \draw[over] (.65,.38)..controls(.65,.05)and(0,.05)..(0,-.25);\end{scope}
 \begin{scope}\clip (-.325,-.57) circle(.21);
 \draw[over] (-.65,-.25)..controls(-.65,-.56)and(0,-.56)..(0,-.93);\end{scope}}
\newcommand{\positions}{%
 \begin{tikzpicture}[scale=.95]
 \foreach \i/\xx in {0/-45,1/0,2/45}{
 \begin{scope}[xshift=\xx mm]
  \draw[guide](-1.55,1.63)--(1.55,1.63);
  \draw[guide](-1.55,-1.12)--(1.55,-1.12);
  \braidpic
  \foreach\x in {-.65,0,.65}{\draw[strand] (\x,-.93)--(\x,-1.12);}
  \draw[strand](-.65,1)--(-.65,1.63);
  \ifcase\i
   \draw[strand](0,1)--(0,1.63);\draw[strand](.65,1)--(.65,1.63);
   \node[lbl] at (0,-1.50){$3\to3$};
  \or
   \draw[strand](0,1)--(0,1.63);
   \draw[conn](.65,1)..controls(.65,1.6)and(1.35,1.6)..(1.35,1)--(1.35,-1.12);
   \fill[fill=extremum](1,1.45)circle(.064);
   \node[lbl] at (0,-1.50){$2\to4$};
  \or
   \draw[conn](0,1)..controls(0,1.6)and(.65,1.6)..(.65,1);
   \fill[fill=extremum](.325,1.45)circle(.064);
   \node[lbl] at (0,-1.50){$1\to3$};
  \fi
 \end{scope}}
 \end{tikzpicture}}
\newcommand{\closures}{%
\begin{tikzpicture}[scale=1.06]
 \begin{scope}[xshift=-31mm]\openblock{0}\caps{0}
 \node[lbl] at(0,-1.92){$(12)(34)(56)$};\end{scope}
 \begin{scope}[xshift=31mm]\openblock{0}\caps{60}
 \node[lbl] at(0,-1.92){$(23)(45)(61)$};\end{scope}
\end{tikzpicture}}

\newcommand{\heightfig}{%
\begin{tikzpicture}[x=3.97cm,y=2.24cm,>=Stealth]
\foreach \origin in {0,1.48}{
 \begin{scope}[shift={(\origin,0)}]
  \draw[thin,-{Stealth[length=4pt]}] (0,-.02)--(0,1.12) node[above=-2pt,lbl]{$h$};
  \draw[thin,-{Stealth[length=4pt]}] (-.025,0)--(1.085,0) node[right=-1pt,lbl]{$u$};
  \node[lbl,below] at(0,0){$0$};\node[lbl,below] at(1,0){$1$};
 \end{scope}}
 \draw[guide](0,.8)--(1/3,.8)--(1/3,0);
 \draw[guide](0,.2)--(2/3,.2)--(2/3,0);
 \draw[conn] (0,1)--(1/3,.8)--(2/3,.2)--(1,0);
 \node[lbl,left]at(0,1){$1$};\node[lbl,left]at(0,.8){$1-\varepsilon/2$};
 \node[lbl,left]at(0,.2){$\varepsilon/2$};
 \node[lbl,above]at(.68,.72){$h_{\alpha}$};
 \foreach \p in {(0,1),(.333333,.8),(.666667,.2),(1,0)}{\fill[accent]\p circle(1.55pt);}
 \begin{scope}[shift={(1.48,0)}]
  \node[lbl,left]at(0,1){$1$};\draw[thin](-.01,1)--(.01,1);
  \draw[guide] (0,.2)--(.5,.2)--(.5,0);
  \node[lbl,left]at(0,.2){$\varepsilon/2$};
  \draw[strand] plot[domain=0:1,samples=60] (\x,{.8*\x*(1-\x)});
  \node[lbl,above]at(.5,.35){$h_{\beta}=2\varepsilon u(1-u)$};
  \fill[fill=extremum](.5,.2)circle(1.9pt);
  \fill[ink](0,0)circle(1.55pt);\fill[ink](1,0)circle(1.55pt);
  \node[lbl,below] at(.5,0){$\frac12$};
 \end{scope}
\end{tikzpicture}}
\newcommand\pretzelfig{%
\begin{tikzpicture}[x=.96cm,y=.86cm]
\foreach \i in {0,...,4}{
 \begin{scope}[shift={(2*\i,0)}]
  \foreach \j in {0,1,2}{
   \begin{scope}[shift={(0,-.68*\j)}]
    \draw[strand] (.38,0)..controls(.38,-.3) and(-.38,-.38)..(-.38,-.68);
    \draw[strand] (-.38,0)..controls(-.38,-.3) and(.38,-.38)..(.38,-.68);
    \begin{scope}\clip(0,-.34)circle(.21);
     \draw[over](-.38,0)..controls(-.38,-.3) and(.38,-.38)..(.38,-.68);
    \end{scope}
   \end{scope}}
  \ifnum\i<4
    \draw[conn](.38,0)..controls(.38,.62)and(1.62,.62)..(1.62,0);
    \draw[conn](.38,-2.04)..controls(.38,-2.66)and(1.62,-2.66)..(1.62,-2.04);
  \fi
 \end{scope}}
 \draw[conn](-.38,0)..controls(-.38,.91) and(.18,.93)..(.95,.93)
   --(7.22,.93)..controls(8.1,.93)and(8.38,.91)..(8.38,0);
 \draw[conn](-.38,-2.04)..controls(-.38,-2.95) and(.18,-2.97)..(.95,-2.97)
   --(7.22,-2.97)..controls(8.1,-2.97)and(8.38,-2.95)..(8.38,-2.04);
 \foreach \i [count=\j] in {1,3,5,7}{
   \node[lbl,inner sep=1pt] at (\i,.70) {$x_{\j}$};
   \node[lbl,inner sep=1pt] at (\i,-2.74) {$x_{\j}$};}
 \node[lbl] at (4,1.24) {$x_5$};
 \node[lbl] at (4,-3.28) {$x_5$};
\end{tikzpicture}}

\usepackage{etoolbox}
\makeatletter
\patchcmd{\@maketitle}{\topskip42\p@}{\topskip19.9175\p@}{}{}
\patchcmd{\@setauthors}{\@topsep30\p@}{\@topsep25.985\p@}{}{}
\patchcmd{\@setabstracta}{\skip@20\p@}{\skip@15.985\p@}{}{}
\patchcmd{\@maketitle}{\dimen@34\p@}{\dimen@12.1125\p@}{}{}
\makeatother

\begin{document}
\begin{abstract}
We prove that the bridge number of a classical knot is at most one
more than its delta-crossing number. Equality holds precisely for the
unknot and connected sums of trefoils of either handedness.
If a diagram has $n\geq2$ delta-crossings and its associated plane
multigraph has no two-edge cut, we show that the bridge number
is at most $n$.
We order the vertices so that the edges are monotone in height and
control the extrema contributed by the tangles at the vertices.
For a diagram consisting of $d$ delta-crossings and $q\geq 1$
ordinary triple crossings, the bridge number is at most $d+q$.
\end{abstract}
\maketitle

\section{Introduction}\label{sec:intro}
How many local maxima are needed to realize a knot given by a diagram
of delta-crossings? Each delta-crossing contains three ordinary crossings. Its three strands pass over one another cyclically. The
cyclic condition prevents one from treating them as three strands
placed at distinct constant depths. We control height
along the strands, independently of their depth in the projection.

\begin{figure}[tp]
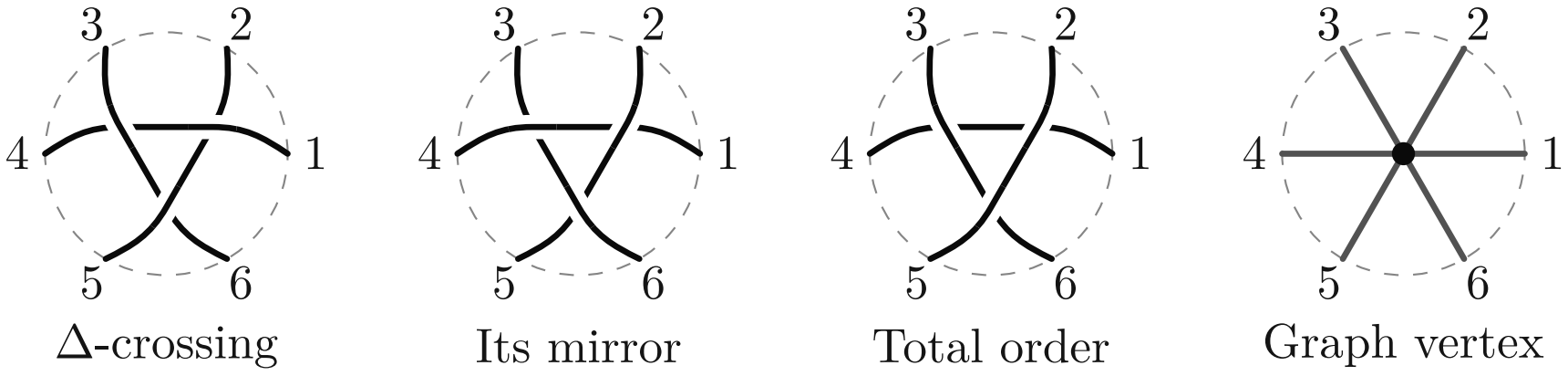

\centering
\firstfig
\setlength{\abovecaptionskip}{5pt}
\caption{A delta-crossing and its mirror, a perturbation of an ordinary
triple point, and the vertex obtained by shrinking the disk.
In the first three panels the strands pair opposite ends.
Compare \cite[Fig.~2]{Tab}.}
\label{fig:delta}
\end{figure}

For a classical knot $K\subset S^3$, write $\br(K)$ for the minimum
number of local maxima of a Morse height function on a representative
of $K$ in $\mathbb R^3$. A \emph{$\Delta$-diagram} has disjoint marked
disks in the projection sphere, each containing one of the first two
tangles in Figure~\ref{fig:delta}. Outside the disks the diagram is
a union of disjoint simple arcs. Nakanishi, Sakamoto and Satoh
\cite{NSS} showed that every knot admits such a diagram. The least
number of disks is the \emph{delta-crossing number} $\cdel(K)$.
The unknot admits the zero-disk diagram.

\setlength{\textfloatsep}{9pt plus 3pt minus 2pt}

In a list of comparisons between integer knot invariants,
Jab{\l}onowski \cite[\S5, p.~20, (c3)]{J} proposed the inequality
$2\br(K)-2\leq 2\cdel(K)$. Let $\TT$ denote the class of connected
sums of finitely many trefoils. The handedness of each summand may be
chosen independently, and the empty sum denotes the unknot.

\begin{theorem}\label{thm:main}
For every classical knot $K$,
\begin{equation}\label{eq:main}
 \br(K)\leq\cdel(K)+1.
\end{equation}
Equality holds if and only if $K\in\TT$. In particular, every
nontrivial prime knot other than the two trefoils satisfies
$\cdel(K)\geq\br(K)$.
\end{theorem}

Jab{\l}onowski proved \eqref{eq:main} under either of the hypotheses
$\br(K)\leq3$ and $\br(K)\leq g_c(K)+1$
\cite[Props.~5.2 and~5.3]{J}. Here $g_c(K)$ is the canonical genus,
the least genus of a surface obtained by applying Seifert's algorithm
to a diagram of $K$. His Corollary~5.5 covers connected sums of torus
knots. For $r$ trefoils this already gives equality, since Schubert's
formula gives bridge number $r+1$ and each summand needs only one disk.
Theorem~\ref{thm:main} removes the hypotheses and proves that these
are all the nontrivial equality cases.

Consider a fixed diagram. Shrinking the disks gives a
plane multigraph of degree six. A two-edge cut splits the diagram as
a connected sum. In the absence of such cuts we order the vertices
and draw the edges monotonically in height. The first and last
vertices contribute at most three extrema each, and an intermediate
vertex contributes at most two. The decisive point is to reduce one of these
bounds by at least one. A loop permits a better placement at the
first vertex. In the loopless case we choose the first two vertices
together, using planarity to force several edges between them.
Parity then reduces the bound by two extrema, or one bridge.

Section~\ref{sec:proof} assembles the pieces and gives a bound for
mixed diagrams containing ordinary triple points. Section~\ref{sec:examples}
gives exact values for some connected sums and a family outside both
of the preceding sufficient conditions.

\section*{Methodology}
The mathematical results presented in this paper were obtained independently
by the author through theoretical investigation, mathematical analysis, and
rigorous deductive reasoning. All mathematical ideas, arguments, proof
strategies, and proofs were developed by the author.

The author takes full responsibility for the mathematical content, originality,
and correctness of the manuscript.

\section{Projection graphs and two-edge cuts}\label{sec:graph}

It is useful to allow all eight choices of overpasses on the
triangular shadow of Figure~\ref{fig:delta}. Call such a marked disk
a \emph{block}. Two assignments are cyclic and give the
$\Delta$-crossings. In each of the other six the depth comparisons
give a total order on the strands. Such a block is obtained by a small
perturbation of an ordinary triple crossing with three distinct
depths \cite{Adams}. We continue to require that the exterior arcs
be disjoint.

Let $D$ be a diagram of a knot $K$ with $n\geq1$ blocks.
Shrinking each disk to a point gives a connected $6$-regular plane
multigraph $G$ on $n$ vertices, counting a loop twice in the degree.
Here a plane graph comes with an embedding in the oriented sphere.
At each vertex the traversal of $K$ pairs opposite half-edges in
the cyclic order. We retain the six markings and all crossing data
of the disk when we redraw the graph.

\setlength{\textfloatsep}{15pt plus 8pt minus 5pt}
\begin{lemma}\label{lem:one}
A one-block diagram of a knot represents the unknot or a trefoil.
A trefoil requires a cyclic assignment.
\end{lemma}

\begin{proof}
With the numbering of Figure~\ref{fig:delta}, the exterior arcs form
a noncrossing perfect matching in the complementary disk. Each arc
separates the remaining ends into two sets of even cardinality, so
it joins either adjacent or opposite ends. Joining opposite ends
would close a component consisting of that arc and just one strand
of the block. The only remaining matchings are those of
Figure~\ref{fig:closure}.

\setlength{\intextsep}{8.34pt plus 2pt minus 2pt}
\begin{figure}[htbp]
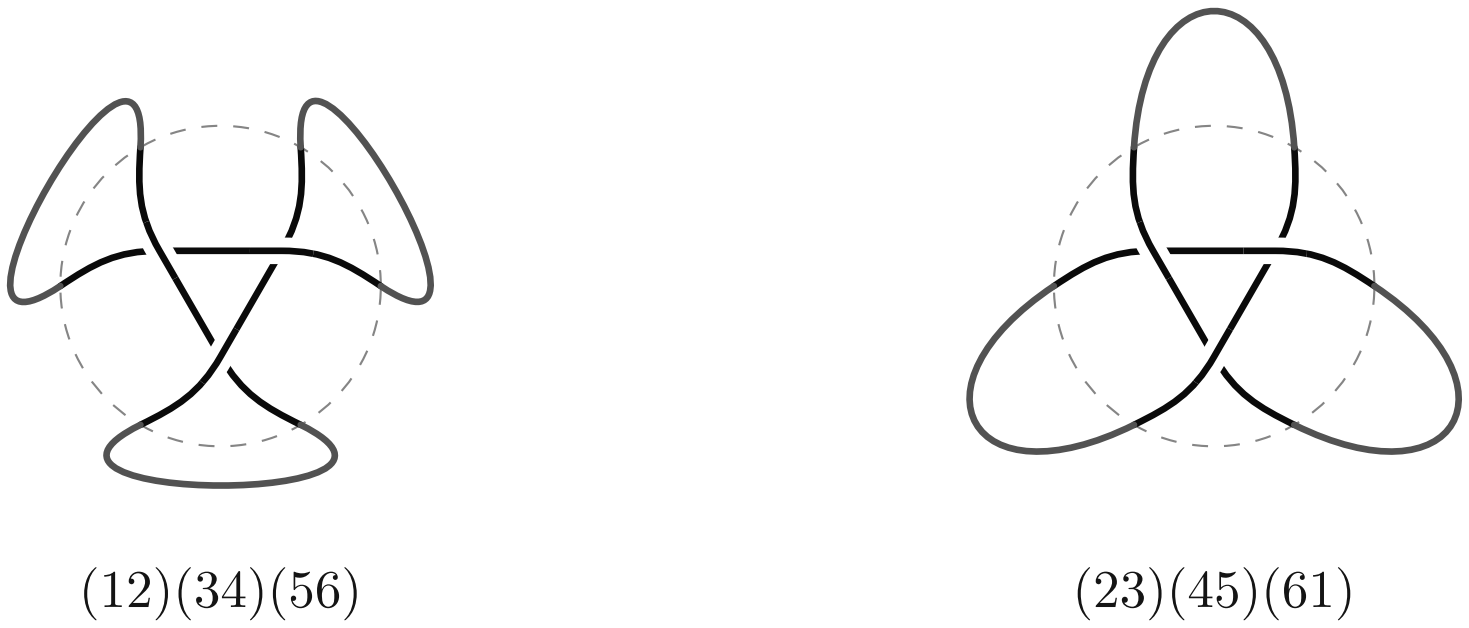

\centering
\setlength{\abovecaptionskip}{3.165pt}
\closures
\caption{The two exterior matchings for a single block. With the
cyclic assignment shown, the left closure is an unknot and the right
closure is a trefoil.}
\label{fig:closure}
\end{figure}

\setlength{\intextsep}{12pt plus 6pt minus 4pt}
With the first matching three Reidemeister~I moves remove the
crossings for every assignment. With the second the shadow is a
triangle with each side doubled. A cyclic assignment gives the
alternating three-crossing trefoil diagram or its mirror. For a
total order the highest strand passes over at both ends of one
side of the triangle. That side and its parallel exterior arc bound
an empty bigon. A Reidemeister~II move removes both crossings and
leaves a one-crossing diagram of the unknot.
\end{proof}

\begin{lemma}\label{lem:cut}
Suppose deleting two edges disconnects $G$. Then
$K=K_1\splic K_2$, where $K_i$ has a diagram with $n_i>0$ blocks
and $n_1+n_2=n$. Every block retains its crossing data.
\end{lemma}

\begin{proof}
For a nonempty proper vertex set $S$, let $\delta(S)$ be the set
of edges joining $S$ to its complement. Its cardinality is even
by the degree sum on $S$ and positive by connectivity. The sum of
the cut sizes of the components after deletion is at most four.
There are therefore exactly two components, and both deleted edges
joined them.

On the projection sphere take a sufficiently small closed regular
neighborhood of one component. The other component lies in one
complementary disk. Both deleted edges leave the neighborhood into
that disk, so its boundary meets the diagram exactly twice, away
from the blocks. Thicken this circle normally to the projection
sphere and cap the resulting annulus above and below the diagram.
This gives a sphere meeting the knot twice. Closing each of the
two arcs along the sphere gives the required diagrams without
introducing crossings. Either summand may be trivial.
\end{proof}

\section{A monotone drawing with a prescribed order}\label{sec:sweep}

In Sections~\ref{sec:sweep}--\ref{sec:strict}, assume that $n\geq2$
and that $G$ has no two-edge cut. Thus $|\delta(S)|\geq4$ for
every nonempty proper $S$. If $v$ were a cut vertex, each component
of $G-v$ would require at least four edges to $v$. Two components
would already exceed its degree. Also $|\delta(\{v\})|\geq4$,
so at most one loop is based at $v$.

If $v$ has a loop, all other vertices lie on one side of it since
$G-v$ is connected. As $v$ has no second loop, the other side is
empty and the two loop ends are consecutive. Enlarge the block
across that side, incorporating the loop as an arc joining the
two adjacent ends, called a \emph{cap}. The empty sides at different
vertices are disjoint, so the enlargements can be made simultaneously.
The resulting graph $H$ is obtained from $G$ by deleting all loops.
It has no cut vertex, and each vertex has degree four or six.

The next lemma combines an $st$-numbering with a plane drawing.
For the general theory see \cite{FMR,ET}. No, Oh and Yoo
\cite[Thm.~1]{NOY} prove the existence of a bisected vertex leveling.
We give the argument with control of the order because the choice
of the second vertex will matter in Section~\ref{sec:strict}.

\begin{lemma}\label{lem:order}
Let $H$ be a connected loopless plane multigraph on at least two
vertices with no cut vertex. Let $s,t$ be distinct adjacent vertices.
There is an ordering from $s$ to $t$ in which each intermediate
vertex has both an earlier and a later neighbor. Every such ordering
admits a plane drawing with the vertices in the specified order from
top to bottom, strictly height-monotone edges, and the original
cyclic orders of half-edges.
\end{lemma}

\begin{proof}
Start with the list $s,t$. Every component induced by the unlisted
vertices has at least two distinct neighbors on the list, since a
sole attachment would be a cut vertex. Join two attachments by a
path whose interior is nonempty and lies in the component. Insert
the interior vertices, in path order, between the earlier and later
attachments. The inserted vertices have the required neighbors and
the relative order of the old vertices is unchanged. Iteration
gives the ordering.

Now fix any such order and an edge $e_*=st$. Every nonempty prefix
induces a connected graph, since one can follow earlier neighbors
to $s$. Suffixes are connected by the same argument with $t$.
On the boundary of a regular neighborhood of a proper nonempty
prefix, read the edges going to the suffix with the prefix on the
left. They all meet one boundary component by connectivity of
the suffix. Cut this cyclic list just after $e_*$ to obtain a
left-to-right order on a horizontal line.

Consider a vertex $v$ between $s$ and $t$. Let $P$ consist of the
vertices before $v$ and $Q$ of those after $v$. Contract a spanning
tree in each of $P$ and $Q$, then remove the remaining edges
internal to either part. Contracting a tree preserves the order
read along its neighborhood boundary. Any internal edge that
becomes a loop cuts off a region disjoint from the remaining
connected opposite part, which includes $v$. Deleting it leaves
the relevant order unchanged. The result is a triangle with
possible edge multiplicities on $P,v,Q$. All three sides occur,
since $e_*$ joins $P$ to $Q$.

\begin{figure}[htbp]
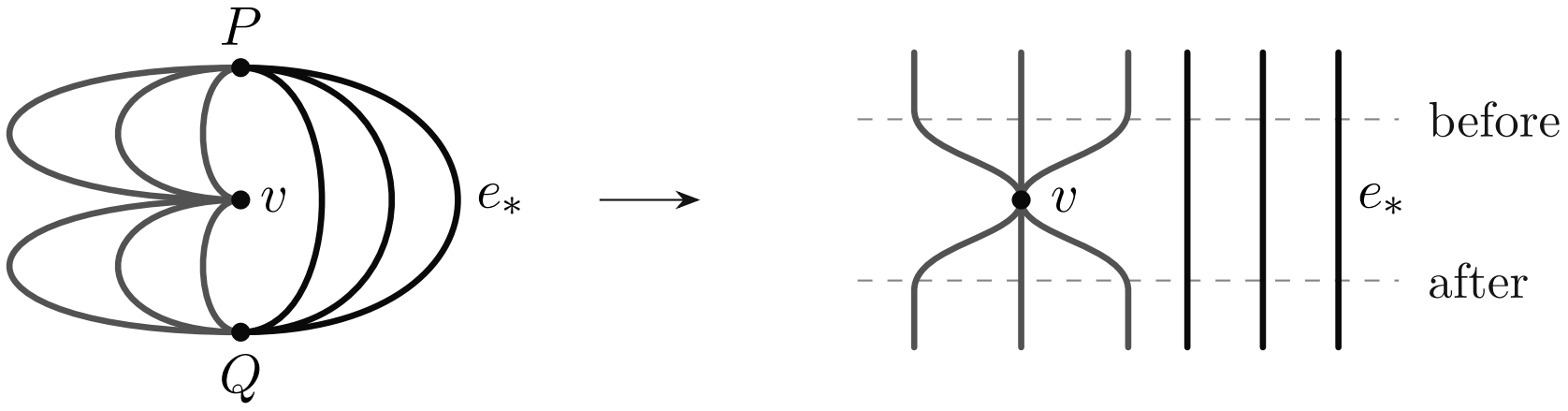

\centering
\cutfig
\caption{The local change in the cut order at $v$. The edges from
$P$ to $v$ form one interval. The edges from $P$ to $Q$, including
the distinguished edge $e_*$, pass through the strip.}
\label{fig:sweep}
\end{figure}

At each corner the edges to either other corner form an interval.
Indeed, two parallel edges bound a disk on the side away from the
third corner, and no edge to that corner can start in this disk.
The order of a parallel family reverses between its ends.
Consequently the incoming interval in the list at $P$ is read
in reverse order at $v$. Merging $P$ with $v$ replaces that
interval by the outgoing interval in the forward order at $v$,
leaving all bypassing edges in place (Figure~\ref{fig:sweep}).
Since $e_*$ joins $P$ to $Q$, it belongs to neither interval.
Thus cutting just after $e_*$ leaves both intervals intact.

The prefix lies above the horizontal cut, so keeping it on the
left means reading from left to right. Draw the incoming and
outgoing edges as two fans in a narrow horizontal strip about $v$.
The other edges pass on either side. Between strips match the
points in order by straight segments. The first fan realizes the
order at $s$ by construction. At the last cut the edges run
disjointly across the annulus between the prefix boundary and a
small circle about $t$. Their cyclic orders as seen from the
prefix and from $t$ are therefore opposite, as required for the
last fan.
\end{proof}

\section{Height in a marked tangle}\label{sec:local}

Use the vertical coordinate in the drawing plane for height and the
perpendicular coordinate for depth. A small box about a vertex of
degree $a$ has $k$ ends on its top face and $a-k$ on its base.
The top ends form a consecutive interval in the cyclic order.
The correspondence with the original projection disk is an
orientation-preserving homeomorphism matching all the marked ends.
It is unique up to isotopy relative to the marks. We extend the
homeomorphism by a product in the depth direction.

\begin{lemma}\label{lem:cost}
For every prescribed interval of upper ends, the tangle in the box
can be placed by an isotopy fixing its ends so that height is
strictly monotone near every end and the number of interior extrema
is at most $M_a(k)$, where
\[
 M_6(k)=|3-k|\qquad\text{and}\qquad
 M_4(k)=
 \begin{cases}
    2 & \text{if $k$ is even},\\
    1 & \text{if $k$ is odd}.
 \end{cases}
\]
\end{lemma}

\begin{proof}
\emph{Six ends.}
Place three consecutive ends on top and the remaining three on the
base. Number the ends in cyclic order starting with the three upper
ones. Grouping the two ends attached directly to each corner of
the central triangle gives either $(12)(34)(56)$ or $(23)(45)(61)$.
The pairing determines the embedded shadow, since the remaining
edges are the sides joining consecutive corners. These two shadows
are realized by the three-strand braid shadows with exchanges
$121$ and $212$, where $1$ exchanges the left two positions and $2$
the right two. Use the matching shadow and prescribe the original
overpass at each corner. This produces three monotone strands
without invoking a braid relation between the two shadows.

For $k<3$ enlarge the specified interval at one end to three
consecutive ends. If $k=0$, take three consecutive ends at one
extreme of the bottom row. Carry the extra $3-k$ ends down one side
of the braid by disjoint nested turns. Each turn adds one maximum
and the cyclic order is unchanged. Applying the construction to
negative height proves the assertion for $k>3$.

\begin{figure}[htbp]
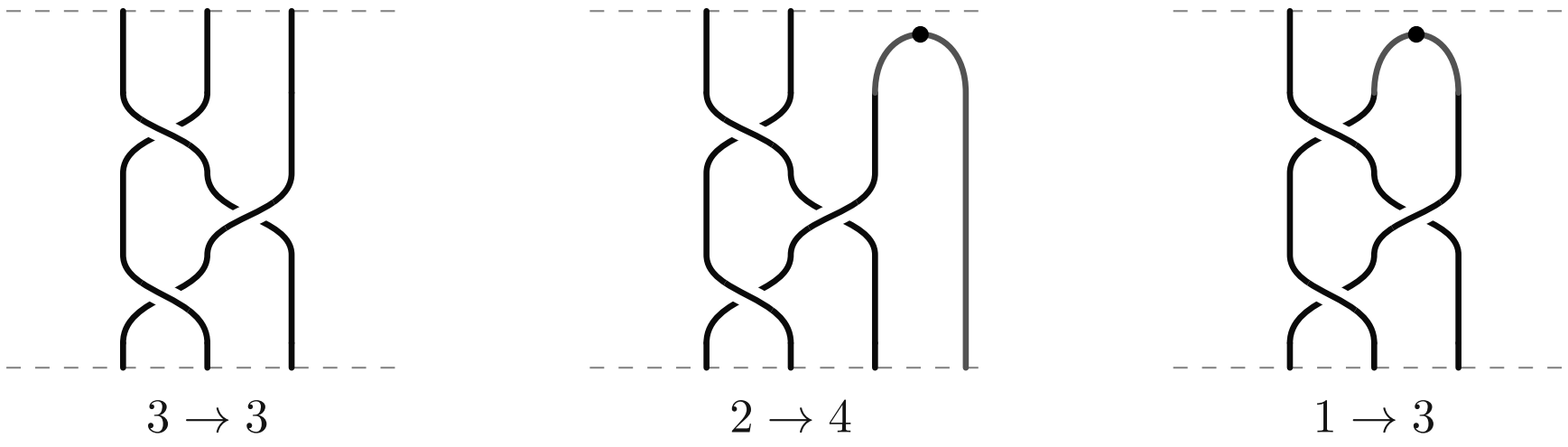

\centering
\positions
\caption{A braid, a turn taking one end to the base, and a cap
arising from a loop. The labels give the numbers of upper and
lower ends. Dots indicate the added maxima.}
\label{fig:braids}
\end{figure}

\emph{The capped tangle.}
Place the two adjacent ends joined by the loop on top of the braid,
together with a neighboring end, as in Figure~\ref{fig:braids}.
Capping the pair above the braid leaves two simultaneously
boundary-parallel strings. More precisely, the strings cobound
disjoint embedded disks with two disjoint arcs of the boundary,
and the disk interiors miss the tangle.

To see this, begin with three vertical strings in $D^2\times[0,1]$.
The motion of the three points along the braid, starting at the
top, extends by isotopy extension to an isotopy of the disk. The
resulting level-preserving homeomorphism takes the vertical strings
to the braid and fixes the top face. Extend it by the identity
across the cap region. In the vertical model one disk runs from
the capped pair to the base, and another joins the remaining
strand to the far side of the box. They are disjoint. Their images
give the desired disks. The homeomorphism may move the bottom
marks, so this argument is used only to establish existence of
the two disks.

\emph{One prescribed upper end.}
Identify the new box with the cylinder $B=D^2\times[0,1]$ so that
the chosen end $p$ is the center of its top face and the other three
ends lie in order along a diameter in the interior of its base.
The existence of the two disks is preserved under this identification.
From now on all four ends are fixed.

Of the two boundary arcs of the disks, let $\alpha$ be the one
starting at $p$ and $\beta$ the other. We first describe an
isotopy of these arcs on $\partial B$. Straighten $\alpha$ radially in a small disk about $p$
that meets no other part of the arcs. Identify
$\partial B\setminus\{p\}$ with the plane so that the base is the
unit disk and the radial coordinate increases up the side and
across the top towards $p$, with constant angular coordinate on
each meridian. The punctured small disk corresponds to the exterior
of a circle of some radius $R>1$.

Choose $r<1$ with all base marks strictly inside the circle of
radius $r$. Take an increasing piecewise linear homeomorphism of
$[0,\infty)$ fixing $[0,r]$ and sending $R$ to~$1$. Its linear
interpolation with the identity gives a radial isotopy that extends
over $p$ and fixes every mark. Now $\alpha$ first crosses the top
radially, then descends a meridian of the side and ends along the
base. The arc $\beta$ lies entirely in the base.

To implement this motion inside the box, let $o=(0,0,1/2)$ and set
\begin{equation}\label{eq:collar}
 F(q,t)=(1-t)q+to,\qquad q\in\partial B,\quad 0\leq t<1 .
\end{equation}
Each ray from $o$ meets the boundary once, so $F$ is injective.
For $t>0$ its image is in the interior. Write $\gamma_s$ for
either boundary arc at time $s$ of the boundary isotopy. Fix
$0<\varepsilon<1$ and lift the motion by
\[
  \widetilde{\gamma}_s(u)
  =F\bigl(\gamma_s(u),\varepsilon u(1-u)\bigr),
  \qquad 0\leq s,u\leq1.
\]

To reach the initial lifts from the given strings, shrink both
disks by $h_\lambda(x)=(1-\lambda)x+\lambda o$ as $\lambda$
increases from $0$ to $\varepsilon$. Join each moving end of a
shrunken string to its original end by a radial segment. This
gives an isotopy fixing the four ends, since the open segments
lie outside $h_\lambda(B)$ on distinct rays.

At $\lambda=\varepsilon$ extend each shrunken disk by the strip
$F(\gamma_0(u),t)$, $0\leq u\leq1$, $0\leq t\leq\varepsilon$.
The two strips are disjoint and meet the smaller box only along
their inner edges. In each extended disk the string with its
radial segments and the arc $\widetilde{\gamma}_0$ bound a
subdisk. Sliding across the two disjoint subdisks gives the
initial lifts while fixing the ends.

We may also interpolate linearly between any two offset functions
with values in $[0,1)$, zero at the ends and positive in the
interior. By injectivity of~\eqref{eq:collar}, throughout the
lifted motion and the interpolation the strings stay disjoint
and meet $\partial B$ only at the four fixed ends. Adjoining
the unchanged exterior arcs gives an isotopy of the whole knot.

On the top portion of $\alpha$ increase $t$ linearly from $0$
to $\varepsilon$. Keep it constant on the side and decrease it
linearly to zero on the base. On the side the height $z$ goes
to $(1-\varepsilon)z+\varepsilon/2$. Thus the height of the
whole string decreases strictly through the successive values
\[
       1,\qquad 1-\varepsilon/2,\qquad \varepsilon/2,\qquad 0.
\]
On $\beta$ put $t=4\varepsilon u(1-u)$. The height is then
$2\varepsilon u(1-u)$, with a single maximum. This gives the
required placement for any choice of $p$. The monotone joins can
be smoothed without creating critical points.

\begin{figure}[htbp]
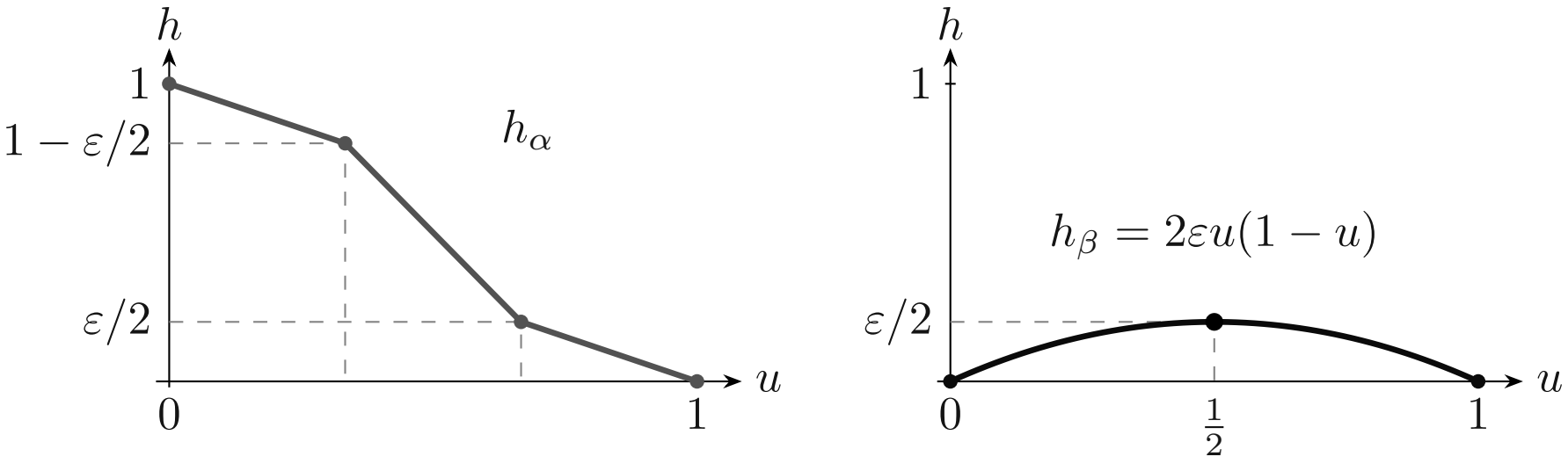

\centering
\heightfig
\caption{Heights of the strings in \eqref{eq:collar} for
$\varepsilon=2/5$. The three parts of $\alpha$ occupy equal
parameter intervals. Only $\beta$ contributes an extremum.}
\label{fig:heights}
\end{figure}

\emph{The remaining four-end cases.}
For $k=2$ temporarily put one upper end at the adjacent extreme
of the bottom row in a smaller box. Use the case $k=1$, then turn
that end back up outside the smaller box, adding one minimum.
For $k=0$ turn the sole upper end down, adding one maximum.
In both cases extend all other ends monotonically. The extensions
are disjoint planar arcs in the annulus between the two projected
boxes. They are obtained by shrinking the marked disk and extending
the ends in their original order without a twist. Reversing height
treats $k=3,4$.
\end{proof}

\section{The strict bound for diagrams without two-edge
cuts}\label{sec:strict}
The drawings of $H$ have the same cyclic orders, so an
orientation-preserving homeomorphism identifies their regular
neighborhoods. Extend this map across the complementary disks. The
resulting homeomorphism of the sphere is isotopic to the identity.
Carry the marked disks through this isotopy in a thickened sphere,
then use a point off the drawing as infinity. Thus inserting the
tangles of Lemma~\ref{lem:cost} into the drawing of
Lemma~\ref{lem:order} preserves the knot type.

Edges outside the boxes may be drawn as smooth graphs over height.
Their joins to the monotone end collars can be smoothed without new
extrema. Small perturbations make the extrema nondegenerate and their
heights distinct. Let $E$ be their total number. A closed curve has
equally many maxima and minima, so
\begin{equation}\label{eq:estimate}
2\br(K)\leq E\leq 3+3+2(n-2)=2n+2 .
\end{equation}
Only the first and last boxes can contribute three extrema. To
improve the right-hand bound in \eqref{eq:estimate} it suffices to
reduce it by one, since $E$ is even. A four-end box in the first
position accomplishes this. A six-end intermediate box with two,
three or four upper ends does so as well. The next lemma supplies
such a box when there are no loops.

\begin{lemma}\label{lem:pair}
A connected loopless 6-regular plane multigraph $G$ on $n\geq3$
vertices with no two-edge cut has a pair $u,v$ joined by
$m\in\{2,3,4\}$ edges such that $G-\{u,v\}$ is connected.
\end{lemma}

\begin{proof}
There is no cut vertex by Section~\ref{sec:sweep}. If no pair
separates $G$, choose any pair joined by parallel edges. Such a pair
exists because $G$ has $3n$ edges, whereas a simple plane graph has
at most $3n-6$.

Otherwise, over all separating pairs $x,y$ and all components of
$G-\{x,y\}$, choose a component of minimum order $h$. Write $A$ for
its vertex set. Every component of $G-\{x,y\}$ has edges to both $x$
and $y$, since neither is a cut vertex.

On $A\cup\{x,y\}$ retain precisely the edges incident to $A$. Every
vertex in $A$ retains degree six and $x,y$ each have degree at least
one. The degree sum is therefore at least $6h+2$, whereas a simple
plane graph on $h+2$ vertices has degree sum at most $6h$. Hence
there are parallel edges joining $u,v$ with $u\in A$.

After deleting $u,v$ at least one of $x,y$ remains. Every other
original component is intact and was adjacent to both $x,y$. There is
at least one such component. Hence all surviving vertices outside $A$
are connected to each other. A further component would be contained
in $A\setminus\{u,v\}$ and would contradict minimality of $h$. In
either case $|\delta(\{u,v\})|=12-2m\geq4$, giving $m\leq4$.
\end{proof}

\begin{proposition}\label{prop:strict}
If $n\geq2$ and $G$ has no two-edge cut, then $\br(K)\leq n$.
\end{proposition}

\begin{proof}
If $G$ has a loop, choose its vertex first in $H$ and any neighbor
last. Lemma~\ref{lem:order} gives the order and the first box saves
one extremum. If $G$ is loopless and $n=2$, the six edges occur in
reverse cyclic orders at the two vertices. The opposite pairings then
close up into three components, contrary to the knot hypothesis.

It remains to consider a loopless graph with $n\geq3$. Contract one
edge joining the pair $u,v$ from Lemma~\ref{lem:pair} and discard the
resulting loops. Call the new vertex $w$. Deleting $w$ leaves a
connected graph by the lemma. Deleting any other vertex amounts to
contracting in a connected graph. Thus the contracted graph has no cut
vertex.

Both $u$ and $v$ have neighbors outside the pair, since $m\leq4$.
Choose such a neighbor $t$ of $u$. Order the contracted graph from
$w$ to $t$ and replace $w$ by $u,v$ in that order. Now $v$ has
earlier neighbor $u$ and a later neighbor outside the pair. All other
intermediate vertices retain an earlier and a later neighbor. Since
$ut$ is an edge, Lemma~\ref{lem:order} applies to this order on the
original embedded graph. At $v$ precisely the $m$ edges to $u$ arrive
from above, so $M_6(m)\leq1$.

In all possible cases $E\leq2n+1$. Evenness gives $E\leq2n$.
\end{proof}

\section{Equality and connected sums}\label{sec:proof}
We now allow two-edge cuts. Starting from a diagram $D$ with $n\geq1$
blocks, apply Lemma~\ref{lem:cut} recursively until there are no more
such cuts. Call the remaining diagrams terminal. Each cut reduces
the number of blocks in both pieces, so this process terminates.
Neither minimality of $D$ nor uniqueness of the splitting is needed.

\begin{theorem}\label{thm:diagram}
For any such decomposition let $p$ count terminal diagrams having at
least two blocks and let $u$ count terminal one-block diagrams of the
unknot. Then
\begin{equation}\label{eq:leaves}
\br(K)\leq n+1-p-u .
\end{equation}
In particular, $\br(K)=n+1$ holds precisely when all terminal
diagrams are one-block trefoils. In this case every block of $D$ has
a cyclic assignment.
\end{theorem}

\begin{proof}
Write $K_i$ for the terminal knots and $n_i$ for their block counts.
Schubert's formula \cite{Sch54,Schul} gives
\[
\br(K)-1=\sum_i(\br(K_i)-1),\qquad \sum_i n_i=n .
\]
This formula permits trivial summands since the unknot has bridge
number one. Equivalently,
\[
n+1-\br(K)=\sum_i\bigl(n_i+1-\br(K_i)\bigr).
\]
For $n_i\geq2$, the corresponding term is at least one by
Proposition~\ref{prop:strict}. For a one-block unknot it is exactly
one. By Lemma~\ref{lem:one} the only other possibility is a one-block
trefoil. It has bridge number two, being nontrivial and the closure
of the two-strand braid $\sigma_1^{\pm3}$. Its contribution to the
last sum is zero. Summing proves \eqref{eq:leaves} and both
directions of the equality statement. All original assignments
survive the cuts.
\end{proof}

\begin{proof}[Proof of Theorem~\ref{thm:main}]
The unknot has $\cdel=0$ and $\br=1$. For a nontrivial knot apply
Theorem~\ref{thm:diagram} to a $\Delta$-diagram with $n=\cdel(K)$
blocks. It gives \eqref{eq:main}, and equality requires a sum of $n$
trefoils.

Conversely, if $K$ is a sum of $r$ trefoils, take $r$ copies of the
right-hand diagram of Figure~\ref{fig:closure}, choosing the mirror
of each as needed. Join them along exterior arcs. Then $\cdel(K)\leq
r$ while Schubert's formula gives $\br(K)=r+1$. By \eqref{eq:main} we
have $\cdel(K)=r$. For a nontrivial prime knot other than a trefoil, strictness
of \eqref{eq:main} and integrality give the asserted stronger bound.
\end{proof}

\begin{corollary}\label{cor:mix}
Suppose a knot diagram consists of $d$ delta-crossings and $q\geq1$
ordinary triple crossings, with no other crossings. Then $\br(K)\leq
d+q$. In particular $\br(K)\leq c_3(K)$ for any nontrivial knot,
where $c_3$ denotes the minimum number of triple crossings in a
diagram using only triple crossings.
\end{corollary}

\begin{proof}
Perturb each triple point in its own disk to a triangle with a total
order on its strands. At least one block is noncyclic, so
Theorem~\ref{thm:diagram} excludes $\br(K)=d+q+1$.
\end{proof}

\begin{corollary}\label{cor:sum}
If $\cdel(J)=\br(J)$ and $T_1,\ldots,T_r$ are trefoils of either
hand, then
\begin{equation}\label{eq:sum}
\cdel(J\splic T_1\splic\cdots\splic T_r)=\cdel(J)+r .
\end{equation}
\end{corollary}

\begin{proof}
By Theorem~\ref{thm:main}, $J\notin\TT$. The sum is still outside
$\TT$ by unique prime decomposition \cite{Li,Sch49}. Its
delta-crossing number is therefore at least its bridge number
$\br(J)+r$. Joining diagrams gives the opposite inequality.
\end{proof}

\section{Examples}\label{sec:examples}
\subsection{Exact values after adding trefoils}
Jab{\l}onowski \cite[Tables 3 and 4]{Tab} lists $4a1,5a1,5a2,6a1$ as
prime knots with $\cdel=2$. These nontrivial knots are distinct from
the trefoils, so Theorem~\ref{thm:main} forces $\br=2$. Adding $r$
trefoils gives $\cdel=r+2$ by \eqref{eq:sum}. In particular, for the
figure-eight knot and a mirror pair of trefoils,
\[
\cdel(4_1\splic 3_1\splic\overline{3_1})=4 .
\]
The bridge number of this sum is four, so \eqref{eq:main} alone gives
only the lower bound three. The equality classification raises the
lower bound to four without any general additivity assumption on
$\cdel$.

\subsection{A family outside the two sufficient conditions}
For odd $m\geq5$ let $P_m=P(3,\ldots,3)$ be the pretzel with $m$
twist boxes. Each box is a two-strand braid with three half-twists.
At both top and bottom, join the right end of box $i$ to the left end
of box $i+1$, with indices modulo $m$. Traversing two boxes advances
the top left index by two. Since $m$ is odd, the diagram is a knot.

\begin{figure}[htbp]
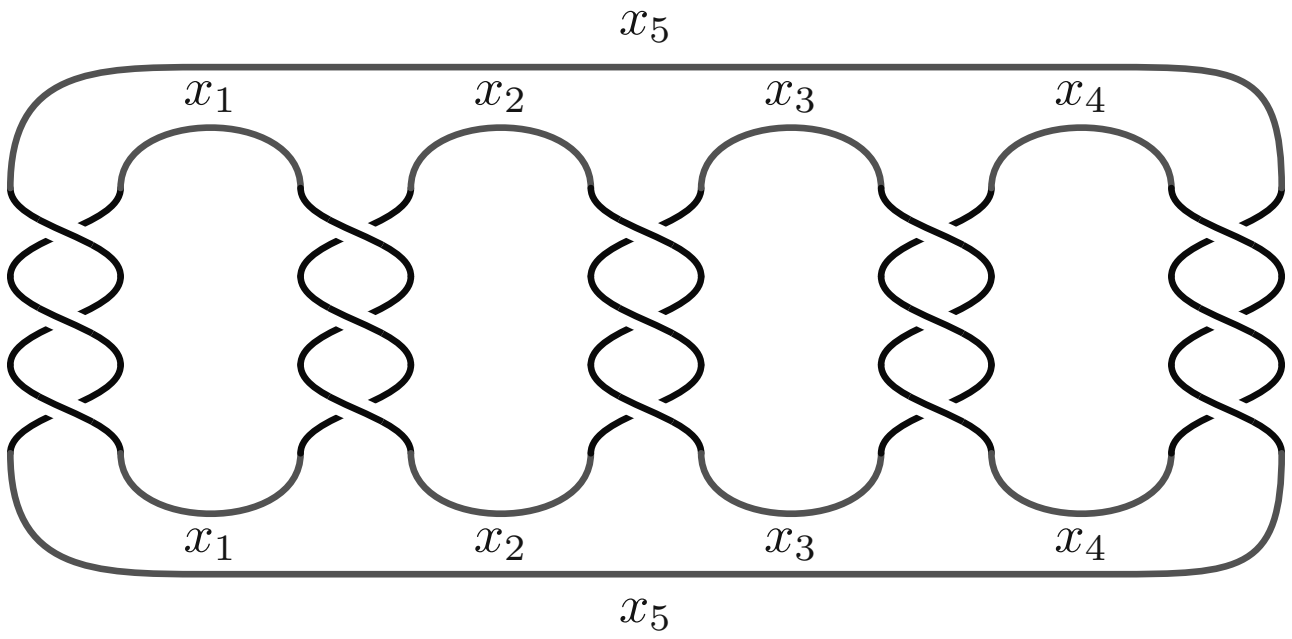

\centering
\pretzelfig
\caption{The five-box pretzel. The labels $x_i\in\mathbb F_3$
on the upper arcs can be chosen independently. Each lower arc
then has the indicated color.}
\label{fig:pretzel}
\end{figure}

The bridge count $\br(P_m)=m$ is a special case of the Montesinos
link result of Boileau and Zieschang \cite{BZ}. We give a direct
calculation. Each upper connecting arc in Figure~\ref{fig:pretzel}
can be drawn with one maximum, and there are no others. For the
reverse bound, count Fox 3-colorings, including constant ones
\cite{Fox}. At a crossing the two under-colors sum to twice the
over-color in $\mathbb F_3$. The transformation through a single
half-twist is
\[
A(x,y)=(2x-y,x),\qquad (A-I)^2=0,\qquad A^3=I \text{ over }\mathbb
F_3 .
\]
The other twist convention uses $A^{-1}$. Thus each box reproduces
its ordered input colors. All $3^m$ assignments on the top arcs
extend uniquely, since the bottom connections match the top ones.

A representative with $b$ maxima has at most $3^b$ colorings. Project
generically preserving height and sweep downwards. Only a maximum can
introduce a free color. At each crossing the two incoming colors
determine both outgoing colors, and a minimum only imposes a
consistency condition. Invariance of the count gives $b\geq m$.

Orient the knot with each top left end directed into its box. The
strands in each box then run in opposite directions. Oriented
smoothing gives two small circles per box and one circle along each
of the top and bottom rows. Seifert's algorithm therefore yields
\[
g_c(P_m)\leq \frac{3m-(2m+2)+1}{2}=\frac{m-1}{2}.
\]
Thus $\br(P_m)>3$ and $\br(P_m)>g_c(P_m)+1$, outside both sufficient
conditions of \cite[Props.~5.2--5.3]{J}. A member of $\TT$ with
bridge number $m$ has genus $m-1$ by genus additivity
\cite[Ch.~2]{Li}. Since $g\leq g_c$, we have $P_m\notin\TT$ and
consequently $\cdel(P_m)\geq m$.

\vspace{\baselineskip}
\section*{Tool Use}
The author developed all mathematical arguments and proofs independently.
During final editing, the author used ChatGPT (OpenAI) only to correct
grammar and improve the clarity of the English prose. The manuscript was
typeset in \LaTeX{}, and the figures were drawn with TikZ.

\vspace{\baselineskip}
% Bibliography

\end{document}